\documentclass[12pt]{amsart}
\usepackage{graphicx}
\usepackage{color}\usepackage{amsmath,amsthm,amssymb,amsfonts}
\usepackage{amsmath}
\usepackage{amssymb}
\newtheorem{teo}{Theorem}[section]
\newtheorem{cor}[teo]{Corollary}
\newtheorem{lema}[teo]{Lemma}
\newtheorem{prop}[teo]{Proposition}
\theoremstyle{definition}
\newtheorem{defn}[teo]{Definition}

\theoremstyle{remark}
\newtheorem{rem}[teo]{Remark}

\numberwithin{equation}{section} 

\newcommand{\N}{\mathbb{N}}
\newcommand{\R}{\mathbb{R}}
\newcommand{\C}{\mathbb{C}}
\newcommand{\D}{\mathbf{D}}
\newcommand{\B}{\mathcal{B}}

\renewcommand{\phi}{\varphi}

\begin{document}

\def\N{\mathbb{N}}
\def\Z{\mathbb{Z}}
\def\K{\mathbb{K}}
\def\R{\mathbb{R}}
\def\D{\mathbb{D}}
\def\C{\mathbb{C}}
\def\T{\mathbb{T}}

\def\dint{\int}
\def\intc{\int_0^1}
\def\intD{\int_{\D}}
\def\intpi{\int_0^{2\pi}}
\def\sumi{\sum_{n=1}^\infty}
\def\dfrac{\frac}
\def\dsum{\sum}
\def\cuadro{\hfill $\Box$}
\def\qed{\hfill $\Box$}
\def\prueba{\vskip10pt\noindent{\it PROOF.}\hskip10pt}
\newcommand{\cuadrosymb}{\mbox{ }~\hfill~{\rule{2mm}{2mm}}}
\renewcommand{\phi}{\varphi}
\newcommand{\X}{X(B_E)}

\newcommand{\Hinf}{H^{\infty}(B_{E})}
\newcommand{\NN}{{\mathbb N}}
\def\L{{\cal L}}
\def\P{{\cal P}}
\def\B{\mathcal{B}(B_E)}
\def\Bo{\mathcal{B}_0(B_E)}
\def\Bal{\mathcal{B}^\alpha(B_E)}
\def\H{\cal H}
\def\KO{{\cal K}}

\def\HX{{\cal H}(X)}
\def\HY{{\cal H}(Y)}
\def\HZ{{\cal H}(Z)}
\def\bnum{\begin{enumerate}} \def\enum{\end{enumerate}}
\def\ba{\begin{eqnarray*}}
\def\ea{\end{eqnarray*}}

\def\be{\begin{equation}}
\def\ee{\end{equation}}

\def\r{\right}
\def\d{\displaystyle}
\def\lh{{\langle}}
\def\rh{{\rangle}}
\def\Rad{\mathop{\text{\rm{Rad}}}\nolimits}
\def\id{\mathop{\hbox{\rm id}}\nolimits}
\def\rad{\mathop{\hbox{\rm rad}}\nolimits}
\def\wcj{{\bar w}}
\def\zcj{{\bar z}}
\def\nuc{\big|K_z(\wcj)\big|}
\def\tp{\hat\otimes}
\def\I{{1\over 2\pi}\int_{-\pi}^\pi}
\def\II{\int_{0}^1}
\def\qfor{\quad\mbox{ for }\quad}
\def\e{\varepsilon}
\def\o{\over}
\newcommand{\BB}{{\mathbb B}}
\def\s{\sum_{n=1}^\infty}
\def\sf{\sum_{n\ge 0}}
\def\nl{\nolimits}

\title[Spectrum essential spectrum]{Spectrum and essential spectrum of composition operators on Hardy spaces  }

\author[Gallardo-Gutiérrez]{Eva A. Gallardo-Gutiérrez}
\address{Eva A. Gallardo-Guti\'errez,
Departamento de An\'alisis Matem\'atico y Matem\'atica Aplicada,
Facultad de C. Matem\'aticas,
Universidad Complutense de
Madrid,
Plaza de Ciencias 3, 28040 Madrid,  Spain\\
and Instituto de Ciencias Matem\'aticas ICMAT,
Madrid,  Spain }
\email{eva.gallardo@mat.ucm.es}
\author[Lindstr{\"o}m] {Mikael Lindstr{\"o}m}\address{Mikael
Lindstr{\"o}m. Department of Mathematics,  Abo Akademi
University. FI-20500  Abo, Finland}
\email{mikael.lindstrom@abo.fi}

\thanks{The first author is partially supported by Plan Nacional  I+D grant no. PID2025-169474NB-C21 and by
 the Spanish Ministry of Science and Innovation, through the ``Severo Ochoa Programme for Centres of Excellence in R\&D'' CEX2023-001347.}


\date{November 2026}




\begin{abstract} Let $\varphi$ be an analytic selfmap of the unit disc $\D$ with $\varphi(0)=0$ and $0<|\varphi'(0)|<1$. We prove a conjecture of T.~Gamelin which asserts that whenever the composition operator $C_\varphi$ on $H^\infty(\D)$ has essential spectral radius $r_{e,H^\infty}(C_\varphi)=1$, its essential spectrum is the whole closed unit disc. More precisely, we show that
$$\sigma_{H^\infty}(C_\varphi)=\sigma_{w,H^\infty}(C_\varphi)=\sigma_{e,H^\infty}(C_\varphi)=\overline{\D},$$
and that in fact $C_\varphi-\lambda I$ fails to be lower semi-Fredholm for every $\lambda\in\overline{\D}$. The proof constructs, for each such $\lambda$ and each $n$, an $n$-dimensional almost invariant subspace for $C_\varphi^*-\lambda I$. On the Hardy space $H^2(\D)$ we show that the essential spectrum and the Weyl spectrum of $C_\varphi$ coincide, so that
$$\sigma_{H^2}(C_\varphi)=\sigma_{e,H^2}(C_\varphi)\cup\{\varphi'(0)^n:\ n=0,1,2,\dots\},$$
where $\sigma_{e,H^2}(C_\varphi)$ is a compact connected set containing the origin. This sharpens a result of Gallardo-Guti\'errez and Matache \cite{GM}, in which the essential spectrum is replaced by a compact connected set.
\end{abstract}

\maketitle

\section{Introduction}

Let  $\D$  denote the open unit disc in the complex plane  and $H(\D)$  the linear space of all analytic functions on $\D.$ Let $H^2(\D)$ be the classical Hardy space  of functions
$f\in H(\D)$ such that $$||f||_{H^2} =\Big(\sup_{r\in(0,1)}\int_0^{2\pi}|f(re^{i\theta})|^2\frac{d\theta}{2\pi}\Big)^{1/2} < \infty.$$
The space $H^\infty(\D)$ consists of the functions $f\in H(\D)$ such that $$||f||_{H^\infty} = \sup_{z\in \D} |f(z)| < \infty.$$

\smallskip

Every analytic selfmap $\varphi$ of $\D$ induces a composition operator $C_\varphi f=f\circ\varphi$, which is clearly bounded on $H^\infty(\D)$ and, by Littlewood's Subordination Principle, also bounded on $H^2(\D)$. For background on composition operators on classical spaces of analytic functions, we refer to the monographs of Cowen and MacCluer \cite{CM1} and Shapiro \cite{S1}.

\smallskip

In this paper we focus on symbols with an attracting fixed point inside the disc. More precisely, we assume throughout that $\varphi(0)=0$ and $0<|\varphi'(0)|<1$. In this setting the behaviour of $C_\varphi$ is clearly governed by the iterates $\varphi_n=\varphi\circ\cdots\circ\varphi$ ($n$ times). By K\"onigs' theorem, the normalized iterates $\varphi_n/\varphi'(0)^n$ converge uniformly on compact subsets of $\D$ to an analytic function $\sigma$, called the \emph{K\"onigs eigenfunction} of $\varphi$. It is the unique solution in $H(\D)$ of Schr\"oder's equation
$$\sigma\circ\varphi=\varphi'(0)\,\sigma$$
with $\sigma'(0)=1$, and it satisfies $\sigma(0)=0$.

\medskip

For such symbols, we study the spectrum and the essential spectrum of $C_\varphi$ on both $H^\infty(\D)$ and $H^2(\D)$, and the K\"onigs eigenfunction plays a central role in both settings. On $H^\infty(\D)$ we concentrate on the case $r_{e,H^\infty}(C_\varphi)=1$. As we recall in Section 3, the essential spectral radius is then either $0$ or $1$, and in the first case the essential spectrum reduces to $\{0\}$.

\medskip

The starting point of our work on $H^\infty(\D)$ is a theorem of L.~Zheng \cite{ZL}. For symbols with an attracting fixed point in $\D$, Zheng showed that there are only two possibilities. Either $C_\varphi$ is power compact, in which case its essential spectral radius is $0$, or the spectrum of $C_\varphi$ is the whole closed unit disc. In the second case it is natural to ask whether the essential spectrum is also the full closed disc. T.~Gamelin conjectured that it is (see, for instance, the comment after Theorem 7.1 in \cite{GGL}). \emph{Our main result confirms Gamelin's conjecture:} if $r_{e,H^\infty}(C_\varphi)=1$, then
$$\sigma_{H^\infty}(C_\varphi)=\sigma_{w,H^\infty}(C_\varphi)=\sigma_{e,H^\infty}(C_\varphi)=\overline{\D}.$$

\medskip

On $H^2(\D)$,Gallardo-Guti\'errez and Matache \cite{GM} showed that $\sigma_{H^2}(C_\varphi)$ is the union of a compact connected set containing the origin, the Schr\"oder eigenvalues $\varphi'(0)^n$ and the point $1$. As a byproduct of our approach, we identify this compact connected set: it can be taken to be the essential spectrum of $C_\varphi$, which in this setting coincides with the Weyl spectrum. That is,
$$\sigma_{H^2}(C_\varphi)=\sigma_{e,H^2}(C_\varphi)\cup\{\varphi'(0)^n:\ n=0,1,2,\dots\}.$$

\medskip

The paper is organized as follows. Section 2 collects some preliminaries on the spectra of operators on Banach spaces; most of this material can be found in M\"uller's monograph \cite{MV}. In Section 3 we prove our main result, namely, that the essential spectrum of $C_\varphi$ on $H^\infty(\D)$ is the full closed unit disc whenever $r_{e,H^\infty}(C_\varphi)=1$. As a by-product, we recover Zheng's result that the spectrum is the closed disc as well. Finally, in Section 4 we show that the Weyl spectrum and the essential spectrum of $C_\varphi$ on $H^2(\D)$ coincide, and we use this to describe $\sigma_{H^2}(C_\varphi)$.

\subsection*{Acknowledgements}
This paper is the culmination of a research project developed over several visits between the authors. We are grateful to  Abo Akademi University and Universidad Complutense de Madrid for their hospitality during these stays.

\section{Some basic facts about spectra of operators on Banach spaces}

Let $X,Y$ be complex Banach spaces and $T\in\mathcal B(X,Y)$. The operator $T$ is called \emph{Fredholm} if
$$\dim\ker T<\infty \quad\text{and}\quad \operatorname{codim} T(X)=\dim\big(Y/T(X)\big)<\infty .$$
The second condition already implies that $T(X)$ is closed in $Y$ (see \cite{MV}). Since $T(X)^{\perp}=\ker T^*$ and, for closed $T(X)$, $\big(Y/T(X)\big)^*$ is isometrically isomorphic to $T(X)^{\perp}$, we get
$$\dim\big(Y/T(X)\big)=\dim\ker T^*$$
whenever $T(X)$ is closed and $\dim\big(Y/T(X)\big)<\infty$. Recall also that $T$ is Fredholm if and only if there is $S\in\mathcal B(Y,X)$ such that $ST-I_X$ and $TS-I_Y$ are compact.

\medskip

Moreover, $T$ is called \emph{upper semi-Fredholm} if $T(X)$ is closed in $Y$ and $\dim\ker T<\infty$, and \emph{lower semi-Fredholm} if $T(X)$ is closed in $Y$ and $\dim\big(Y/T(X)\big)<\infty$. We shall use the following characterization (Theorem 16.8 in \cite{MV}): an operator $T\in\mathcal B(X)$ is upper semi-Fredholm if and only if there are a closed subspace $M\subseteq X$ of finite codimension and $\varepsilon>0$ such that
$$\|Tx\|\ge\varepsilon\|x\| \qquad\text{for all } x\in M .$$

\medskip

If $\dim\ker T<\infty$ or $\dim\big(Y/T(X)\big)<\infty$, the \emph{index} of $T$ is defined by
$$\operatorname{ind}(T)=\dim\ker T-\dim\big(Y/T(X)\big)\in\mathbb Z\cup\{\pm\infty\}.$$

\medskip

For the sake of completeness, we include the proof of the following well-known fact.

\begin{teo}\label{strong}
Let $T\in\mathcal B(X)$ be a Fredholm operator with $\operatorname{ind}(T)=0$. Then $T$ is injective if and only if it is surjective.
\end{teo}

\begin{proof}
Since $\operatorname{ind}(T)=0$, we have $\dim\ker T=\dim\big(X/T(X)\big)$. Hence $\ker T=\{0\}$ if and only if $X/T(X)=\{0\}$, that is, if and only if $T(X)=X$.
\end{proof}

\medskip

\begin{defn}
Let $X$ be a Banach space and $T\in\mathcal B(X)$. The \emph{essential spectrum} and the \emph{Weyl spectrum} of $T$ are the sets
$$\sigma_e(T)=\{\lambda\in\C:\ T-\lambda I \text{ is not Fredholm}\},$$
$$\sigma_w(T)=\{\lambda\in\C:\ T-\lambda I \text{ is not Fredholm of index zero}\}.$$
\end{defn}

Thus $\lambda\in\sigma_w(T)$ if and only if either $\lambda\in\sigma_e(T)$ or $T-\lambda I$ is Fredholm with
$$\operatorname{ind}(T-\lambda I)=\dim\ker(T-\lambda I)-\dim\big(X/(T-\lambda I)X\big)\ne0,$$
that is,
$$\sigma_w(T)=\sigma_e(T)\cup\{\lambda\in\C:\ T-\lambda I \text{ is Fredholm and } \operatorname{ind}(T-\lambda I)\ne0\}.$$
Clearly $\sigma_e(T)\subseteq\sigma_w(T)\subseteq\sigma(T)$.

\medskip

\begin{defn}
Let $X$ be a Banach space and $T\in\mathcal B(X)$. The \emph{essential approximate point spectrum} and the \emph{essential surjective spectrum} of $T$ are the sets
$$\sigma_{\pi e}(T)=\{\lambda\in\C:\ T-\lambda I \text{ is not upper semi-Fredholm}\},$$
$$\sigma_{\delta e}(T)=\{\lambda\in\C:\ T-\lambda I \text{ is not lower semi-Fredholm}\}.$$
\end{defn}

In other words, $\lambda\in\sigma_{\pi e}(T)$ if and only if $(T-\lambda I)X$ is not closed or $\dim\ker(T-\lambda I)=\infty$, while $\lambda\in\sigma_{\delta e}(T)$ if and only if $(T-\lambda I)X$ is not closed or $\dim\big(X/(T-\lambda I)X\big)=\infty$.

\medskip

The four sets $\sigma_e(T)$, $\sigma_w(T)$, $\sigma_{\pi e}(T)$ and $\sigma_{\delta e}(T)$ are compact. The following result is included in Proposition~1 on p.~167 of \cite{MV}.

\begin{lema}\label{hole}
Let $X$ be an infinite-dimensional Banach space and $T\in\mathcal B(X)$. Then
$$\sigma_e(T)=\sigma_{\pi e}(T)\cup\sigma_{\delta e}(T) \qquad\text{and}\qquad \partial\sigma_e(T)\subseteq\sigma_{\pi e}(T)\cap\sigma_{\delta e}(T).$$
\end{lema}

\medskip

\begin{defn}
Let $X$ be a Banach space and $T\in\mathcal B(X)$. The \emph{essential spectral radius} and the \emph{Weyl spectral radius} of $T$ are
$$r_e(T)=\sup_{\lambda\in\sigma_e(T)}|\lambda| \qquad\text{and}\qquad r_w(T)=\sup_{\lambda\in\sigma_w(T)}|\lambda| .$$
The \emph{essential norm} of $T$ is $\|T\|_e=\inf\{\|T-K\|:\ K \text{ compact}\}$; note that $\|T\|_e=0$ if and only if $T$ is compact.
\end{defn}

Recall that $T$ is Fredholm if and only if its adjoint $T^*$ is Fredholm, and in that case $\operatorname{ind}(T^*)=-\operatorname{ind}(T)$. Consequently,
$$\sigma_e(T^*)=\sigma_e(T),\qquad \sigma_w(T^*)=\sigma_w(T),\qquad \sigma_{\pi e}(T^*)=\sigma_{\delta e}(T),\qquad \sigma_{\delta e}(T^*)=\sigma_{\pi e}(T).$$
Moreover, the essential spectral radius satisfies the well-known formula
$$r_e(T)=r_w(T)=\lim_{n\to\infty}\|T^n\|_e^{1/n}\ \le\ \|T\|_e\ \le\ \|T\| .$$

\medskip

We denote by $\sigma_p(T)$ the \emph{point spectrum} of $T$, that is, the set of its eigenvalues, and by $\sigma_{su}(T)=\{\lambda\in\C:\ (T-\lambda I)X\ne X\}$ its \emph{surjective spectrum}.

\begin{teo}\label{hjalpa}
Let $X$ be a Banach space and $T\in\mathcal B(X)$. Then
$$\sigma(T)\setminus\sigma_w(T)\subseteq\sigma_p(T)\cap\sigma_{su}(T).$$
Moreover,
$$\sigma(T)=\sigma_w(T)\cup\sigma_p(T)=\sigma_p(T)\cup\sigma_{su}(T).$$
\end{teo}

\begin{proof}
Let $\lambda\in\sigma(T)\setminus\sigma_w(T)$. Then $T-\lambda I$ is Fredholm of index zero, so by Theorem~\ref{strong} it is injective if and only if it is surjective. Since $T-\lambda I$ is not invertible, it is neither injective nor surjective, that is, $\lambda\in\sigma_p(T)\cap\sigma_{su}(T)$. This proves the first inclusion. Since $\sigma_w(T)$ and $\sigma_p(T)$ are contained in $\sigma(T)$, it also gives $\sigma(T)=\sigma_w(T)\cup\sigma_p(T)$.

\smallskip

Finally, if $\lambda\notin\sigma_p(T)\cup\sigma_{su}(T)$, then $T-\lambda I$ is bijective, hence invertible, and $\lambda\notin\sigma(T)$. Thus $\sigma(T)=\sigma_p(T)\cup\sigma_{su}(T)$.
\end{proof}

\begin{rem}
By Theorem 6.19 in \cite{AA}, $\sigma_p(T^*)=\{\lambda\in\C:\ \overline{(T-\lambda I)X}\ne X\}$. Since $(T-\lambda I)X$ is closed for $\lambda\notin\sigma_w(T)$, the proof above shows that $\sigma(T)\setminus\sigma_w(T)\subseteq\sigma_p(T)\cap\sigma_p(T^*)$.
\end{rem}

\section{The essential spectrum of $C_\varphi$ on $H^\infty(\mathbb D)$}

The aim of this section is to settle Gamelin's conjecture. For symbols with $\varphi(0)=0$ and $0<|\varphi'(0)|<1$, the spectrum of $C_\varphi$ on $H^\infty(\D)$ was described by L.~Zheng \cite{ZL}, who showed that there are only two possibilities for the essential spectral radius: either $r_{e,H^\infty}(C_\varphi)=0$ or $r_{e,H^\infty}(C_\varphi)=1$.
In the first case,
$$\sigma_{H^\infty}(C_\varphi)=\{\varphi'(0)^n:\ n=0,1,2,\dots\}\cup\{0\} \qquad\text{and}\qquad \sigma_{e,H^\infty}(C_\varphi)=\{0\},$$
while in the second case $\sigma_{H^\infty}(C_\varphi)=\overline{\D}$.

\medskip

The second case is characterized by the iterates of $\varphi$. If $\|\varphi_J\|_\infty<1$ for some $J\in\N$, then $C_\varphi^J=C_{\varphi_J}$ is compact on $H^\infty(\D)$, and hence $r_{e,H^\infty}(C_\varphi)=0$. Therefore, if $r_{e,H^\infty}(C_\varphi)=1$, then $\|\varphi_J\|_\infty=1$ for every $J\in\N$.

\medskip

In the case $r_{e,H^\infty}(C_\varphi)=1$ the point spectrum is also easy to describe. By K\"onigs' theorem, every eigenvalue $\lambda\ne1$ of $C_\varphi$ on $H(\D)$ is of the form $\lambda=\varphi'(0)^n$ with $n\ge1$, and the corresponding eigenfunctions are the constant multiples of $\sigma^n$. On the other hand, by Theorem 3.1 in \cite{EGL}, the K\"onigs eigenfunction $\sigma$ belongs to $H^\infty(\D)$ if and only if $r_{e,H^\infty}(C_\varphi)=0$. Hence, when $r_{e,H^\infty}(C_\varphi)=1$, no power $\sigma^n$ with $n\ge1$ lies in $H^\infty(\D)$, and so no $\lambda\ne1$ is an eigenvalue of $C_\varphi$ on $H^\infty(\D)$. Thus
$$\sigma_{p,H^\infty}(C_\varphi)=\{1\}.$$

\medskip

T.~Gamelin conjectured that, when $r_{e,H^\infty}(C_\varphi)=1$, the essential spectrum of $C_\varphi$ on $H^\infty(\D)$ is the whole closed unit disc. To prove this, we use the point evaluation functionals
$$\delta_z(f)=f(z),\qquad f\in H^\infty(\D),\ z\in\D .$$
Clearly $\delta_z\in H^\infty(\D)^*$ and $C_\varphi^*\delta_z=\delta_{\varphi(z)}$ for every $z\in\D$. We shall also use the pseudo-hyperbolic distance
$$\rho(z,w)=\frac{|z-w|}{|1-\overline{w}z|},\qquad z,w\in\D .$$

\medskip

In order to answer Gamelin's question, we will establish the following key lemma. Broadly speaking, its proof follows the strategy of Theorem 7.27 in \cite{CM1}: approximate eigenvectors of the adjoint $C_\varphi^*$ are built from point evaluations along orbits of $\varphi$. The frame there is different, since the symbol has a fixed point on the boundary and the operator acts on $H^2(\D)$.

\smallskip

In our setting, the idea is the following: if $(z_k)_{k\ge0}$ is an orbit of $\varphi$, then $C_\varphi^*\delta_{z_k}=\delta_{z_{k+1}}$, so for the functional $\sum_{k=0}^{K}\lambda^{-k}\delta_{z_k}$ the expression $$(C_\varphi^*-\lambda I)\sum_{k=0}^{K}\lambda^{-k}\delta_{z_k}$$ telescopes, and only the two end terms survive.

\smallskip

Since $r_{e,H^\infty}(C_\varphi)=1$, the orbit may be started arbitrarily close to the boundary and stays there for a time $J$, so after normalization the initial term is of size $|\lambda|^{J+1}$. The final term lives near the attracting fixed point $0$, where it is well approximated by a combination of the genuine eigenvectors $\Lambda_j$ of $C_\varphi^*$, with eigenvalues $\varphi'(0)^j\ne\lambda$; subtracting a suitable combination of the $\Lambda_j$ removes it up to a small error. This yields an approximate eigenvector for $\lambda$.

\smallskip

To show that $C_\varphi^*-\lambda I$ is not even upper semi-Fredholm we need many such vectors at once: we use $n$ orbits passing through different circles and show, with the help of bounded interpolating functions on the union of the orbits, that the corresponding $n$ functionals span an $n$-dimensional subspace on which $C_\varphi^*-\lambda I$ is uniformly small, an \emph{almost invariant subspace}.

\begin{lema}\label{newpo}
Let $\varphi(0)=0$, $0<|\varphi'(0)|<1$ and $r_{e,H^\infty}(C_\varphi)=1$, and let $\lambda\in\D\setminus\{0\}$ with $\lambda\ne\varphi'(0)^j$ for all $j\ge0$. Then, for every $n\in\N$ and every $\varepsilon>0$, there is an $n$-dimensional subspace $V_n$ of $H^\infty(\D)^*$ such that
$$\|(C_\varphi^*-\lambda I)\,\ell\|\le\varepsilon\,\|\ell\| \qquad\text{for all } \ell\in V_n .$$
Consequently, $C_\varphi^*-\lambda I$ is not upper semi-Fredholm on $H^\infty(\D)^*$, and therefore
$$\lambda\in\sigma_{\pi e}(C_\varphi^*)=\sigma_{\delta e,H^\infty}(C_\varphi)\subseteq\sigma_{e,H^\infty}(C_\varphi).$$
\end{lema}

\begin{proof}
Put $a= \varphi'(0)$, $\alpha=|a|$ and $g(r)=\dfrac{r+\alpha}{1+\alpha r}, \ r\in [0,1]$. Since $\varphi(z)/z$
is a selfmap of $\D$ taking the value $a$ at $0$, a consequence of the Schwarz--Pick lemma (Corollary 1.3 in \cite{G1}) gives
\begin{equation}\label{SP}
|\varphi(z)|\le |z|\,g(|z|),\qquad z\in\D .
\end{equation}
The function $r\mapsto r g(r)$ is strictly increasing on $[0,1]$ with value $1$
at $r=1$; let $\beta\in(\tfrac12,1)$ be defined by $\beta g(\beta)=\tfrac12$.
Fix radii
$$\tfrac12=r_1<r_2<\dots<r_n<\beta ,\qquad s_0:=2r_ng(r_n)<1 .$$
Fix also $p\in\N$ with $\alpha^p<|\lambda|$.

\medskip
We first construct $n$ orbits of $\varphi$ that remain close to the boundary up to time $J$ and then pass through prescribed circles.

Let $J\in\N$. Since $\varphi_J(\D)$ is connected, contains $0$ and
$\sup_{z\in\D}|\varphi_J(z)|=1$, there are $w_1,\dots,w_n\in\D$ with
$|\varphi_J(w_i)|=r_i$. Put
$$z^{(i)}_k:=\varphi_k(w_i)\ \ (k\ge 0),\qquad \zeta_i:=z^{(i)}_J,\ \ |\zeta_i|=r_i .$$
By \eqref{SP} the moduli $|z^{(i)}_k|$ are nonincreasing in $k$ and decrease strictly as long as they are nonzero. Moreover:
\begin{itemize}
\item[(a)] $|z^{(i)}_k|\ge\beta$ for $k<J$ (because
$|z^{(i)}_{J-1}|\,g(|z^{(i)}_{J-1}|)\ge|\zeta_i|\ge\frac12$);
\item[(b)] $2|z^{(i)}_{J+s}|\le s_0$ for $s\ge1$;
\item[(c)] for $k<J$, by \eqref{SP} with $r=|z^{(i)}_k|\ge \frac12$,
$$1-|z^{(i)}_{k+1}|\ \ge\ \frac{(1-r)(1+r)}{1+\alpha r}\ \ge\ \frac{1}{\theta}\,(1-|z^{(i)}_k|),
\qquad \theta:=\frac{2+\alpha}{3}<1 ;$$
\item[(d)] there is $C_0$, independent of $J$ and $i$, with
$|z^{(i)}_{J+s}|\le C_0\alpha^s$ and $|\sigma(\zeta_i)|\le C_0$, since
$\varphi_s/a^s\to\sigma$ uniformly on $\{|z|\le\beta\}$.
\end{itemize}

\medskip
We then show that the first $J+1$ points of these orbits form an interpolating set whose constants do not depend on $J$.

Let $Z_J=\{z^{(i)}_k:\ 0\le k\le J,\ 1\le i\le n\}$.
We distinguish three cases.

\smallskip
First, if the two points lie on the same orbit, say $z^{(i)}_k$ and $z^{(i)}_{k'}$ with $k<k'\le J$, then (c) gives $1-|z^{(i)}_{k'}|\ge\theta^{-1}(1-|z^{(i)}_k|)$, and therefore
$$\rho(z^{(i)}_k,z^{(i)}_{k'})\ \ge\ \rho\big(|z^{(i)}_k|,|z^{(i)}_{k'}|\big)\ \ge\ \frac{1-\theta}{1+\theta}.$$

\smallskip
Second, if the points lie on different orbits but have the same index $k\le J$, then, since $\varphi_{J-k}$ contracts $\rho$, we get
$$\rho(z^{(i)}_k,z^{(j)}_k)\ \ge\ \rho(\zeta_i,\zeta_j)\ \ge\ \rho(r_i,r_j).$$

\smallskip
Finally, if the points lie on different orbits and have indices $k<k'\le J$, we put $s=k'-k$ and apply $\varphi_{J-k'}$; by (a) this yields
$$\rho(z^{(i)}_k,z^{(j)}_{k'})\ \ge\ \rho(z^{(i)}_{J-s},\zeta_j)\ \ge\ \rho(\beta,r_n).$$

\smallskip
Hence $Z_J$ is $\delta_0$-separated with
$$\delta_0=\min\Big\{\frac{1-\theta}{1+\theta},\ \rho(\beta,r_n),\ \min_{i\ne j}\rho(r_i,r_j)\Big\}>0,$$
which is independent of $J$, as claimed.

Next we show that there is $\delta_1>0$, independent of $J$, with
\begin{equation}\label{blaschke}
\prod_{z\in Z_J\setminus\{\zeta_i\}}\rho(\zeta_i,z)\ \ge\ \delta_1,\qquad i=1,\dots,n .
\end{equation}
Indeed, since $-\log x\le C_1(1-x)$ for $x\in[\delta_0^2,1]$, where
$C_1:=\dfrac{\log(1/\delta_0^2)}{1-\delta_0^2}$, and since $|\zeta_i|\le\beta$,
$$-\log\rho(\zeta_i,z)^2\le C_1\big(1-\rho(\zeta_i,z)^2\big)
=C_1\frac{(1-|\zeta_i|^2)(1-|z|^2)}{|1-\overline{\zeta_i}z|^2}
\le\frac{2C_1}{(1-\beta)^2}\,(1-|z|)$$
for $z\in Z_J\setminus\{\zeta_i\}$. By (c),
$1-|z^{(j)}_k|\le\theta^{\,J-k}(1-|\zeta_j|)\le\frac12\theta^{\,J-k}$ for $k\le J$, so
$$\sum_{z\in Z_J}(1-|z|)\le\frac{n}{2(1-\theta)} ,$$
and \eqref{blaschke} holds with
$\delta_1:=\exp\Big(-\dfrac{C_1\,n}{2(1-\beta)^2(1-\theta)}\Big)$.

Let $B_i$ be the finite Blaschke product with zero set $Z_J\setminus\{\zeta_i\}$ and
put $h_i:=B_i/B_i(\zeta_i)$, $M:=1/\delta_1$. Then
$$\|h_i\|_\infty\le M,\qquad h_i(\zeta_i)=1,\qquad h_i=0\ \text{on } Z_J\setminus\{\zeta_i\}.$$
For an integer $q\ge p$, which will be fixed in the last step of the proof, put $f_i(z):=(z/\zeta_i)^q h_i(z)$. Then
\begin{equation}\label{fi}
\|f_i\|_\infty\le 2^qM,\quad f_i(\zeta_i)=1,\quad f_i=0 \text{ on } Z_J\setminus\{\zeta_i\},
\quad |f_i(z)|\le M(2|z|)^q ,
\end{equation}
and $f_i$ vanishes to order $q\ge p$ at $0$.

\medskip
We now turn to the eigenvectors of $C_\varphi^*$ associated with the attracting fixed point $0$.

Since $\sigma'(0)=1$, there are a neighbourhood $U\subseteq\D$ of $0$ and $\rho_0>0$ such that $\sigma$ maps $U$ injectively onto $\{|w|<2\rho_0\}$; let $\sigma^{-1}$ denote the inverse of $\sigma|_U$. For $j\ge0$ define
$$\Lambda_j(f):=(f\circ\sigma^{-1})^{(j)}(0),\qquad f\in H^\infty(\D).$$
Then $\Lambda_j\in H^\infty(\D)^*$ and, since
$\varphi\circ\sigma^{-1}(w)=\sigma^{-1}(aw)$ near $0$,
$$C_\varphi^*\Lambda_j=a^j\Lambda_j .$$
By the Cauchy estimates for the holomorphic function $f\circ\sigma^{-1}$ on
$\{|w|<2\rho_0\}$, if $z\in U$ and $|\sigma(z)|\le\rho_0$, so that $|\sigma(z)|/(2\rho_0)\le\frac12$, then
\begin{equation}\label{taylor}
\Big\|\delta_z-\sum_{j<p}\frac{\sigma(z)^j}{j!}\Lambda_j\Big\|\le 2\Big(\frac{|\sigma(z)|}{2\rho_0}\Big)^p .
\end{equation}

\medskip
Finally, we combine the orbits with the eigenvectors $\Lambda_j$ to obtain $n$ approximate eigenvectors $\ell_1,\dots,\ell_n$ of $C_\varphi^*$, and we use the functions $f_i$ to show that they are uniformly linearly independent.

Let $N\in\N$ be so large that $C_0\alpha^{N+1}\le\rho_0$ and that
the disc $\{|z|\le C_0\alpha^{N+1}\}$ is contained in $U$. This condition does not depend on $J$ and remains true for larger $N$. By (d), $z^{(i)}_{J+N+1}\in U$ and $|\sigma(z^{(i)}_{J+N+1})|=|a^{N+1}\sigma(\zeta_i)|\le\rho_0$.
Since $\lambda\ne a^j$, we may define
$$\ell_i:=\sum_{k=0}^{J+N}\lambda^{J-k}\,\delta_{z^{(i)}_k}\;-\;\sum_{j<p}\gamma^{(i)}_j\Lambda_j,
\qquad
\gamma^{(i)}_j:=\frac{\lambda^{-N}\,\big(a^{N+1}\sigma(\zeta_i)\big)^j}{j!\,(a^j-\lambda)} .$$
Using $C_\varphi^*\delta_{z_k}=\delta_{z_{k+1}}$, $C_\varphi^*\Lambda_j=a^j\Lambda_j$ and
$\sigma(z^{(i)}_{J+N+1})=a^{N+1}\sigma(\zeta_i)$ we get
$$(C_\varphi^*-\lambda I)\ell_i=\lambda^{-N}\Big(\delta_{z^{(i)}_{J+N+1}}-\sum_{j<p}\frac{\sigma(z^{(i)}_{J+N+1})^j}{j!}\Lambda_j\Big)
-\lambda^{J+1}\delta_{z^{(i)}_0},$$
hence by \eqref{taylor} and (d)
\begin{equation}\label{upper}
\|(C_\varphi^*-\lambda I)\ell_i\|\le 2\Big(\frac{C_0\alpha}{2\rho_0}\Big)^p\Big(\frac{\alpha^p}{|\lambda|}\Big)^N+|\lambda|^{J+1}=:\eta(J,N),
\end{equation}
and $\eta(J,N)\to0$ as $J,N\to\infty$ because $\alpha^p<|\lambda|<1$.

Now let $\ell=\sum_{1\le j\le n} c_j\ell_j$ and choose $i$ with $|c_i|=\max_{1\le j\le n}|c_j|$. Since $f_i$
vanishes to order $\ge p$ at $0$, $\Lambda_j(f_i)=0$ for $j<p$, and by \eqref{fi}
$$\ell(f_i)=c_i+\sum_{j=1}^n c_j\sum_{s=1}^{N}\lambda^{-s}f_i\big(z^{(j)}_{J+s}\big).$$
By \eqref{fi}, (b) and (d),
$$\sum_{s\ge1}|\lambda|^{-s}\big|f_i(z^{(j)}_{J+s})\big|
\le M s_0^{\,q-p}\,(2C_0)^p\sum_{s\ge1}\Big(\frac{\alpha^p}{|\lambda|}\Big)^s=:M\kappa_q,$$
and $\kappa_q\to0$ as $q\to\infty$. Fix $q\ge p$ with $nM\kappa_q\le\frac12$
($q$ depends on $\lambda$ and $n$, but not on $J,N$). Then
$|\ell(f_i)|\ge\frac12|c_i|$, so
\begin{equation}\label{lower}
\|\ell\|\ \ge\ \frac{\max_j|c_j|}{2^{q+1}M}.
\end{equation}
In particular $\ell_1,\dots,\ell_n$ are linearly independent; let
$V_n=\mathrm{span}\{\ell_1,\dots,\ell_n\}$. By \eqref{upper} and \eqref{lower}, for
$\ell\in V_n$,
$$\|(C_\varphi^*-\lambda I)\ell\|\le n\max_j|c_j|\,\eta(J,N)\le n\,2^{q+1}M\,\eta(J,N)\,\|\ell\| ,$$
which is $\le\varepsilon\|\ell\|$ for $J,N$ large.

\medskip
It remains to show that $C_\varphi^*-\lambda I$ is not upper semi-Fredholm. Suppose $C_\varphi^*-\lambda I$ were upper semi-Fredholm. Then there are a closed subspace
$W\subseteq H^\infty(\D)^*$ of finite codimension $m$ and $\gamma>0$ with
$\|(C_\varphi^*-\lambda I)\ell\|\ge\gamma\|\ell\|$ for all $\ell\in W$. Apply the first part with
$n=m+1$ and $\varepsilon<\gamma$: then $V_n\cap W\ne\{0\}$, a contradiction.
Hence $C_\varphi^*-\lambda I$ is not upper semi-Fredholm, and in particular, $C_\varphi-\lambda I$ is not Fredholm.
\end{proof}

\medskip

We can now answer Gamelin's question in the affirmative.

\begin{teo}\label{gamelin}
Let $\varphi(0)=0$, $0<|\varphi'(0)|<1$ and $r_{e,H^\infty}(C_\varphi)=1$. Then
$$\sigma_{H^\infty}(C_\varphi)=\sigma_{w,H^\infty}(C_\varphi)=\sigma_{e,H^\infty}(C_\varphi)=\overline{\D}.$$
Moreover, $C_\varphi-\lambda I$ is not lower semi-Fredholm on $H^\infty(\D)$ for any $\lambda\in\overline{\D}$.
\end{teo}

\begin{proof}
By Lemma~\ref{newpo},
$$\D\setminus\big(\{0\}\cup\{\varphi'(0)^j:\ j\ge0\}\big)\subseteq\sigma_{\delta e,H^\infty}(C_\varphi)\subseteq\sigma_{e,H^\infty}(C_\varphi).$$
The set on the left is dense in $\overline{\D}$, and $\sigma_{\delta e,H^\infty}(C_\varphi)$ is closed, so $\sigma_{\delta e,H^\infty}(C_\varphi)=\overline{\D}$, because $\|C_\varphi\|=1$. Since
$$\sigma_{\delta e,H^\infty}(C_\varphi)\subseteq\sigma_{e,H^\infty}(C_\varphi)\subseteq\sigma_{w,H^\infty}(C_\varphi)\subseteq\sigma_{H^\infty}(C_\varphi)\subseteq\overline{\D},$$
all these sets coincide with $\overline{\D}$.
\end{proof}

\begin{rem}
If $|\varphi'(0)|<|\lambda|<1$, one may take $p=1$ in the proof of Lemma~\ref{newpo}. Then $\Lambda_0=\delta_0$, and the approximate eigenvectors take the simpler form
$$\ell_i=\sum_{k=0}^{J+N}\lambda^{J-k}\,\delta_{z^{(i)}_k}-\frac{\lambda^{-N}}{1-\lambda}\,\delta_0 .$$
\end{rem}

\section{The spectrum and the essential spectrum of $C_\varphi$ on $H^2(\mathbb D)$}

In this section we turn to the Hardy space $H^2(\D)$, still assuming that $\varphi(0)=0$ and $0<|\varphi'(0)|<1$. Our starting point is a result of Gallardo-Guti\'errez and Matache \cite{GM}, which states that $\sigma_{H^2}(C_\varphi)$ is the union of a compact connected set containing the origin, the Schr\"oder eigenvalues $\varphi'(0)^n$ and the point $1$. Our aim is to identify this compact connected set with the essential spectrum of $C_\varphi$. To this end, we study the set $\sigma_{w,H^2}(C_\varphi)\setminus\sigma_{e,H^2}(C_\varphi)$ and show that it is empty.

\medskip

We first show that the spectrum is determined by the Weyl spectrum and the Schr\"oder eigenvalues. By K\"onigs' theorem,
$$\{1\}\subseteq\sigma_{p,H^2}(C_\varphi)\subseteq\{\varphi'(0)^n:\ n=0,1,2,\dots\}.$$
On the other hand, each $\varphi'(0)^n$ belongs to $\sigma_{H^2}(C_\varphi)$, as we show below. Hence Theorem~\ref{hjalpa} yields
\begin{equation}\label{weyl}
\sigma_{H^2}(C_\varphi)=\sigma_{w,H^2}(C_\varphi)\cup\{\varphi'(0)^n:\ n=0,1,2,\dots\}.
\end{equation}

\medskip

Next we describe the point spectrum of the adjoint. Since $\varphi(0)=0$, the function $C_\varphi z^k=\varphi^k$ has a zero of order at least $k$ at the origin for every $k\ge0$. Consequently, the polynomials of degree at most $n$ form an invariant subspace of $C_\varphi^*$ for every $n$. Therefore, with respect to the orthonormal basis $(z^n)_{n\ge0}$ of $H^2(\D)$, the matrix of $C_\varphi^*$ is upper triangular with diagonal entries $\overline{\varphi'(0)^n}$, $n\ge0$. In particular, every $\overline{\varphi'(0)^n}$ is an eigenvalue of $C_\varphi^*$, so $\varphi'(0)^n\in\sigma_{H^2}(C_\varphi)$. Moreover, by Exercise 12 on p.~103 of \cite{S1}, these diagonal entries are the only eigenvalues of $C_\varphi^*$, that is,
$$\sigma_{p,H^2}(C_\varphi^*)=\{\overline{\varphi'(0)^n}:\ n=0,1,2,\dots\}.$$

\medskip

Furthermore, $C_\varphi^*=A+K$, where $A$ is $(-1)$-triangular in the sense of \cite{H} and $K$ is compact. Hence, by Theorem~1.2 $(\text{v})$ in \cite{H}, the Weyl spectrum $\sigma_{w,H^2}(C_\varphi^*)$ is a connected set containing the origin. The same therefore holds for
$$\sigma_{w,H^2}(C_\varphi)=\{\overline{\lambda}:\ \lambda\in\sigma_{w,H^2}(C_\varphi^*)\}.$$

\medskip

Finally, we recall a deep result of Poggi-Corradini \cite{PC} relating the essential spectral radius to the integrability of the K\"onigs eigenfunction. Let
$$h(\sigma)=\sup\{p>0:\ \sigma\in H^p\}\in[0,\infty],$$
so that $\sigma\in H^p$ for $0<p<h(\sigma)$ and $\sigma\notin H^p$ for $h(\sigma)<p<\infty$.

\begin{teo}\label{best}
Let $\varphi(0)=0$ and $0<|\varphi'(0)|<1$. Then
$$r_{e,H^2}(C_\varphi)=|\varphi'(0)|^{h(\sigma)/2}.$$
Moreover, $\sigma\notin H^{h(\sigma)}$.
\end{teo}

\medskip

We first describe the point spectrum of $C_\varphi$ on $H^2(\D)$. Since $\sigma^n\in H^2(\D)$ if and only if $\sigma\in H^{2n}(\D)$, Theorem~\ref{best} has the following consequence.

\begin{prop}\label{points}
Let $\varphi(0)=0$ and $0<|\varphi'(0)|<1$. For every $n\ge1$,
$$\sigma^n\in H^2(\D)\iff |\varphi'(0)|^n>r_{e,H^2}(C_\varphi).$$
Consequently,
$$\sigma_{p,H^2}(C_\varphi)=\{1\}\cup\big\{\varphi'(0)^n:\ n\ge1,\ |\varphi'(0)|^n>r_{e,H^2}(C_\varphi)\big\}.$$
\end{prop}

\begin{proof}
Write $h=h(\sigma)$, so that $r_{e,H^2}(C_\varphi)=|\varphi'(0)|^{h/2}$ by Theorem~\ref{best}. If $\sigma^n\in H^2(\D)$, then $\sigma\in H^{2n}(\D)$, hence $h\ge 2n$. Moreover, $h\ne 2n$, because $\sigma\notin H^{h}$. Thus $h>2n$, that is, $|\varphi'(0)|^n>r_{e,H^2}(C_\varphi)$. Conversely, if $|\varphi'(0)|^n>|\varphi'(0)|^{h/2}$, then $2n<h$, and so $\sigma\in H^{2n}(\D)$, that is, $\sigma^n\in H^2(\D)$ (see also Theorem~2.2 in \cite{EGL}). The description of $\sigma_{p,H^2}(C_\varphi)$ follows, because by K\"onigs' theorem the eigenfunctions of $C_\varphi$ for $\varphi'(0)^n$, $n\ge1$, are exactly the nonzero multiples of $\sigma^n$.
\end{proof}

Since $r_{e,H^2}(C_\varphi)=r_{w,H^2}(C_\varphi)$, the eigenvalues $\varphi'(0)^n\ne1$ of $C_\varphi$ lie outside $\sigma_{w,H^2}(C_\varphi)$, and in particular outside $\sigma_{e,H^2}(C_\varphi)$.

\medskip

We now show that the Weyl spectrum and the essential spectrum coincide. Let $\lambda\in\sigma_{w,H^2}(C_\varphi)\setminus\sigma_{e,H^2}(C_\varphi)$ with $\lambda\ne1$. Then $|\lambda|\le r_{w,H^2}(C_\varphi)=r_{e,H^2}(C_\varphi)$, the operator $C_\varphi-\lambda I$ is Fredholm, and
$$\operatorname{ind}(C_\varphi-\lambda I)=\dim\ker(C_\varphi-\lambda I)-\dim\ker(C_\varphi^*-\overline{\lambda}I)\ne0 .$$
By Proposition~\ref{points}, $\lambda$ is not an eigenvalue of $C_\varphi$, so $\dim\ker(C_\varphi-\lambda I)=0$. Hence $0<\dim\ker(C_\varphi^*-\overline{\lambda}I)<\infty$, that is, $\overline{\lambda}\in\sigma_{p,H^2}(C_\varphi^*)$. Since $\sigma_{p,H^2}(C_\varphi^*)=\{\overline{\varphi'(0)^n}:\ n=0,1,2,\dots\}$ and $1=\varphi'(0)^0$, we conclude that
$$\sigma_{w,H^2}(C_\varphi)\setminus\sigma_{e,H^2}(C_\varphi)\subseteq\{\varphi'(0)^n:\ n=0,1,2,\dots\}.$$
On the other hand,
$$\sigma_{w,H^2}(C_\varphi)\setminus\sigma_{e,H^2}(C_\varphi)=\{\lambda\in\C:\ C_\varphi-\lambda I \text{ is Fredholm and } \operatorname{ind}(C_\varphi-\lambda I)\ne0\}$$
is an open subset of $\C$, since the set of Fredholm operators is open and the index is locally constant on it. Being open and countable, this set is empty. Combining this with \eqref{weyl}, we obtain the main result of this section.

\begin{teo}\label{mainH2}
Let $\varphi(0)=0$ and $0<|\varphi'(0)|<1$. Then
$$\sigma_{e,H^2}(C_\varphi)=\sigma_{w,H^2}(C_\varphi)$$
is a compact connected set containing the origin, and
$$\sigma_{H^2}(C_\varphi)=\sigma_{e,H^2}(C_\varphi)\cup\{\varphi'(0)^n:\ n=0,1,2,\dots\}.$$
\end{teo}

In other words, the compact connected set in the theorem of Gallardo-Guti\'errez and Matache \cite{GM} can be taken to be the essential spectrum of $C_\varphi$.

\medskip

\subsection{A final remark}

We conclude with some remarks on the size of $\sigma_{H^2}(C_\varphi)$. For every bounded operator $T$ on a Banach space, Theorem~\ref{hjalpa} gives $\sigma(T)=\sigma_w(T)\cup\sigma_p(T)$. Since $r_w(T)=r_e(T)$, it follows that
$$\sigma(T)\subseteq\sigma_p(T)\cup\{\lambda\in\C:\ |\lambda|\le r_e(T)\}.$$
For composition operators, a reverse inclusion is given by the following result (Corollary~4.14 in \cite{GLW}). Recall that $\|\delta_z\|_{H^2}=(1-|z|^2)^{-1/2}$ for $z\in\D$.

\begin{teo}\label{need}
Let $\varphi(0)=0$ and $0<|\varphi'(0)|<1$. Then
$$\{\varphi'(0)^n:\ n=0,1,2,\dots\}\cup\{\lambda\in\C:\ |\lambda|\le\gamma_0(C_\varphi)\}\subseteq\sigma_{H^2}(C_\varphi),$$
where
$$\gamma_0(C_\varphi)=\liminf_{n\to\infty}\Big(\limsup_{|z|\to1}\frac{\|\delta_{\varphi_n(z)}\|_{H^2}}{\|\delta_z\|_{H^2}}\Big)^{1/n}
=\liminf_{n\to\infty}\Big(\limsup_{|z|\to1}\frac{1-|z|^2}{1-|\varphi_n(z)|^2}\Big)^{1/(2n)}\le r_{e,H^2}(C_\varphi).$$
\end{teo}

Combining Theorem~\ref{need} with the inclusion above and with $\sigma_{p,H^2}(C_\varphi)\subseteq\{\varphi'(0)^n:\ n\ge0\}$, we obtain the following estimate.

\begin{cor}
Let $\varphi(0)=0$ and $0<|\varphi'(0)|<1$. Then
\begin{align*}
\{\varphi'(0)^n:\ n\ge0\}\cup\{\lambda\in\C:\ |\lambda|\le\gamma_0(C_\varphi)\}
&\subseteq\sigma_{H^2}(C_\varphi)\\
&\subseteq\{\varphi'(0)^n:\ n\ge0\}\cup\{\lambda\in\C:\ |\lambda|\le r_{e,H^2}(C_\varphi)\}.
\end{align*}
\end{cor}

\begin{rem}
If $\varphi$ is univalent, then $\gamma_0(C_\varphi)=r_{e,H^2}(C_\varphi)$, and the corollary recovers the well-known formula
$$\sigma_{H^2}(C_\varphi)=\{\varphi'(0)^n:\ n=0,1,2,\dots\}\cup\{\lambda\in\C:\ |\lambda|\le r_{e,H^2}(C_\varphi)\}.$$
Indeed, by Shapiro's formula \cite{Sh87}, for every analytic selfmap $\psi$ of $\D$,
$$\|C_\psi\|_{e,H^2}^2=\limsup_{|w|\to1}\frac{N_\psi(w)}{\log\frac{1}{|w|}},$$
where $N_\psi$ is the Nevanlinna counting function of $\psi$. If $\psi$ is univalent, then $N_\psi(w)=\log\frac{1}{|z|}$ when $w=\psi(z)$, and $N_\psi(w)=0$ when $w\notin\psi(\D)$, and
$$\Big(\limsup_{|z|\to1}\frac{1-|z|^2}{1-|\varphi_n(z)|^2}\Big)^{1/(2n)}=\|C_\varphi^n\|_{e,H^2}^{1/n}\longrightarrow r_{e,H^2}(C_\varphi)\qquad(n\to\infty).$$
\end{rem}

\subsection*{Conflict of interest}

On behalf of all authors, the corresponding author states that there is no conflict of interest.

\subsection*{Data availability}
Data sharing not applicable to this article as no datasets were generated or analysed during the current study.

\end{document}